\documentclass[11pt]{amsart}
\usepackage[margin=1in]{geometry}
\usepackage[T1]{fontenc}
\usepackage{lmodern}
\usepackage{amssymb,mathtools}
\usepackage{mathrsfs}
\usepackage{microtype}
\usepackage{hyperref}
\usepackage{xcolor}
\hypersetup{colorlinks=true,
 linkcolor=blue,
 citecolor=blue,
 urlcolor=blue,
 pdftitle={No Hairs Form under Planar Curve Shortening Flow},
 pdfauthor={Sigurd Angenent, Natasa Sesum, Qi Sun}}
\newtheorem{theorem}{Theorem}[section]
\newtheorem{proposition}[theorem]{Proposition}
\newtheorem{lemma}[theorem]{Lemma}
\newtheorem{corollary}[theorem]{Corollary}
\theoremstyle{definition}
\newtheorem{definition}[theorem]{Definition}
\theoremstyle{remark}

\newcommand{\R}{\mathbb R}
\newcommand{\Sone}{S^1}
\title{No Hairs Form under Planar Curve Shortening Flow}
\author{Sigurd Angenent}
\address[Sigurd Angenent]{Department of Mathematics,
  University of Wisconsin--Madison, Madison, WI 53706, USA}
\email{angenent@math.wisc.edu}

\author{Natasa Sesum}
\address[Natasa Sesum]{Department of Mathematics,
  Rutgers University, Piscataway, NJ 08854, USA}
\email{natasas@math.rutgers.edu}

\author{Qi Sun}
\address[Qi Sun]{Department of Mathematics,
  Rutgers University, Piscataway, NJ 08854, USA}
\email{qs176@math.rutgers.edu}
\date{\today}
\begin{document}
\begin{abstract}
We show that the limit curve at the first singular time has no hairs for any smooth closed immersed planar curve shortening flow with primitive initial curve. This confirms Grayson's conjecture (Inventiones '89) and no-hair conjecture for planar curve shortening flow.
\end{abstract}
\maketitle
\section{Introduction}
\label{sec:setup}
For any smoothly immersed curve $\gamma_0:S^1\rightarrow\mathbb R^2$, we denote by $\gamma:\Sone\times[0,T)\to\R^2$ the maximal smoothly immersed curve shortening flow satisfying
\[
\gamma_t=\frac{1}{|\gamma_u|}\,\partial_u
\left(\frac{\gamma_u}{|\gamma_u|}\right)
\]
with $\gamma(u,0)=\gamma_0(u)$,  where $T<+\infty$ is the first singular time. We say that a closed immersion is \emph{primitive} if it is not obtained by going repeatedly around another shorter closed immersion. For example, a circle of multiplicity two is not primitive.

For embedded CSF, the well-known Gage-Hamilton-Grayson theorem \cite{GH86,Gray87} says that any embedded closed curve shrinks to a point and becomes asymptotically circular.
For immersed CSF, much less is known and it has been a longstanding conjecture that no hair could form at the first singular time; see \cite[Theorem~6.1(II)(b), p.~972]{Oaks94}, \cite[p.~176]{CZ01}, \cite[p.~3]{Haettenschweiler15} for related discussions. In particular, Grayson \cite[p.~178]{Gray89} conjectured that any balanced figure eight (Definition~\ref{def:figure-eight},  \ref{def:balanced-figure-eight}) shrinks to a point.

Only very special cases are known so far in the literature. It follows from Grayson~\cite[p.~178]{Gray89} (see also \cite[Remark, p.~200]{angenent1991parabolic}) that any balanced figure eight symmetric with respect to the origin shrinks to one point. More recently, \cite[Theorem~1]{DHW18} shows that any balanced figure eight with an interior reflection symmetry and exactly two inflection points shrinks to a point. An unpublished idea of Grayson \cite{Grayson1989Private} rules out the case that a hair contains a line segment; see also \cite[page 11]{AngenentEtAl2024}.

In this paper, we confirm the no-hair conjecture for any immersed planar CSF with primitive initial curve. As a corollary, any balanced figure eight shrinks to a point, which confirms Grayson's conjecture. Our argument relies on bounding the number of the complex zeros of the holomorphic extension of the graph difference function and is independent of previous known arguments on ruling out hairs.

We start by introducing the notion of the limit curve. The following lemma follows from \cite[Theorem~1.6 and the preceding paragraph]{Grayson1989} and \cite[Section~6]{Angenent1990}.
\begin{lemma}\label{lem:limit-curve}
There is a unique Lipschitz map $\gamma_T:\Sone\to\R^2$ such that
\[
 \lim_{t\uparrow T}\sup_{u\in\Sone}
 |\gamma(u,t)-\gamma_T(u)|=0.
\]
\end{lemma}
\begin{definition}\label{def:limit-curve}
The parametrized map $\gamma_T:\Sone\to\R^2$ in Lemma~\ref{lem:limit-curve} is called the \emph{limit curve} at time $T$.
\end{definition}
We set $\gamma(u,T)=\gamma_T(u)$, so $\gamma$ extends continuously
to $\Sone\times[0,T]$. The limit curve $\gamma_T$ need not be immersed and may
be constant on nontrivial intervals or on all of $\Sone$ (CSF shrinks to a point in the latter case).
\begin{definition}\label{def:hair}
We say the limit curve $\gamma_T$ \emph{has a hair} if there are disjoint compact intervals $J_1,J_2\subset\Sone$, each with nonempty interior, such that each restriction $\gamma_T|_{J_i}$ is a homeomorphism onto its image and as subsets of $\R^2$,
\[
 \gamma_T(J_1)=\gamma_T(J_2).
\]
\end{definition}

Our main result can be stated as follows.
\begin{theorem}\label{thm:main}
For any smooth primitive closed immersion $\gamma_0:\Sone\to\R^2$, the limit curve $\gamma_T$ has no hairs.
\end{theorem}
In the proof, a hypothetical hair gives rise to two regular graphical branches with the same limit arc. Their difference satisfies a scalar linear parabolic equation. A local backward uniqueness theorem (Theorem~\ref{thm:analytic-scalar}), based on holomorphic extension and counting complex zeros, excludes this agreement (Sections~\ref{sec:analytic-scalar}--\ref{sec:spatial-log}).

\begin{definition}[{Following \cite[p.~177]{Gray89}}]\label{def:figure-eight}
We say that a smooth immersion $\eta:S^1\to\R^2$ is a \emph{figure eight} if it has turning number zero and it has exactly one self-intersection.
\end{definition}
It is known that a figure eight divides the plane into three regions, two of which have finite area; see \cite{Gray89}.
\begin{definition}[{Following \cite[p.~768]{DHW18}}]\label{def:balanced-figure-eight}
We say that a figure eight is \emph{balanced} if the areas enclosed by its two loops are equal.
\end{definition}
\begin{figure}[htbp]
  \centering
  \includegraphics[width=0.85\linewidth]{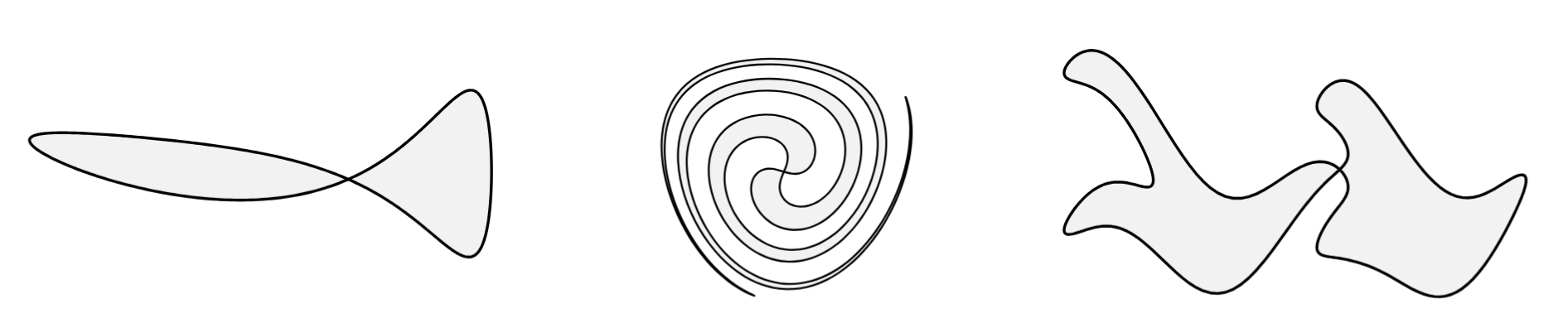}
  \caption{Examples of balanced figure eights.}
  \label{fig:balanced-figure-eights}
\end{figure}
It is known that area of any balanced figure decreases to zero as $t\rightarrow T$. If the limit curve were nonconstant, the limit curve would trace an arc of positive length at least twice, which is impossible by Theorem~\ref{thm:main}.
\begin{corollary}[Grayson's conjecture]\label{cor:figure eight}
If the initial curve $\gamma_0$ is a balanced figure eight, then there exists a point $p\in\R^2$ such that
\[
\lim_{t\uparrow T}\sup_{u\in S^1}|\gamma(u,t)-p|=0.
\]
\end{corollary}
\subsection{Open questions}
We list some further questions here.

The asymptotic affine shape of a special class of balanced figure eights was studied in \cite{CS24}. Thanks to Corollary \ref{cor:figure eight}, any balanced figure eight shrinks to a point. It is natural to ask whether the asymptotic affine shape can be characterized for any balanced figure eight.

For CSF in $\R^n$, the conclusion of Lemma \ref{lem:limit-curve} still holds and one still has the notion of the limit curve; see for example \cite[Lemma 3.21]{Haettenschweiler15} and \cite[Lemma 6.4]{sun24}. It is interesting to ask whether hairs can form for CSF in higher codimensions with primitive initial curve.
\subsection{AI Usage}
We summarize the use of ChatGPT in this work where the models are GPT-5.6 Sol, GPT-6 Astra and GPT-6.2 Astra.

In the middle of July, being asked to confirm Grayson's conjecture without more information, at first ChatGPT did not complete the goal. Then the authors collected some special cases of balanced figure eights for ChatGPT to try one by one, including the directional two-graph case, the case of total absolute curvature no more than $4\pi$, and the case of no more than $2$ inflection points without symmetry assumptions. ChatGPT produced some partial results. The initial hope in the directional two-graph case was to get a uniform estimate for perturbations with convex projections; see \cite[Lemma 1.8]{sun24} and \cite[Page 3]{Sun25Sing}. The proposed route did not work. However, surprisingly, ChatGPT found an argument in this special case.

Around the end of July, ChatGPT found arguments for more special cases of balanced figure eights, including two inflection points with total absolute curvature no more than $6\pi$ or isoperimetric ratio no more than $36\pi$, etc. The authors collected and picked the special cases that ChatGPT worked out and put them together for ChatGPT to read. ChatGPT reduced the general case of balanced figure eights to the two-graph case by introducing the foliations. 

For the attempts on the more general no-hair conjecture, given the proof of Grayson's conjecture, in August and September, it claimed some special cases but not the general case.

In the meantime, the authors have been working on checking, understanding and simplifying the argument that ChatGPT produced. 

Around the middle of October, the authors collected and picked the special cases of immersed CSF that ChatGPT has worked out and put them together for ChatGPT to read, including any balanced figure eight, any immersed CSF with no more than two self-intersection points, total absolute curvature no more than $4\pi$ and locally convex CSF. Built on those special cases, ChatGPT came up with the idea of the current paper to confirm the no-hair conjecture for planar CSF. The key functional $\mathcal L$ is a modification of part of the proof in the balanced figure eight case.

The authors have checked, rewritten and reorganized this paper and they take full responsibility for the correctness of the argument.

\subsection*{Acknowledgments:} The second author has been supported by NSF grant DMS 2505574.
\section{Preliminaries}
\label{sec:geometry}

We use $\Sone=\R/(2\pi\mathbb Z)$, with fixed parameter $u$
and arclength $s$. Write $\mathbf T=\gamma_s$ for the unit tangent,
$\mathbf N$ for the counterclockwise unit normal, and $\kappa$ for the
signed curvature.

\begin{definition}\label{def:transversality}
We say that the self-intersections of $\gamma(\cdot,t)$ are
\emph{pairwise transverse} if, for every $u,v\in\Sone$ with
$u\ne v$ and $\gamma(u,t)=\gamma(v,t)$,
\[
 \det\bigl(\gamma_s(u,t),\gamma_s(v,t)\bigr)\ne0.
\]
\end{definition}

\begin{definition}\label{def:intersections}
We define the \emph{self-intersection number} $\mathcal I_\gamma(t)$ of the curve $\gamma(\cdot,t)$ to be the number of the unordered pairs:
\[
\mathcal I_\gamma(t):=\#\{\{u,v\}\subset\Sone:u\ne v,\ \gamma(u,t)=\gamma(v,t)\}.
\]
\end{definition}
The next lemma follows from the Sturmian theorem
\cite{Angenent1988}; see also \cite[Section~2.5 and Lemma~3.3]{AngenentClosed}.
\begin{lemma}\label{lem:crossings}
If $\gamma_0$ is primitive, there is $t_*\in(0,T)$ such that for $t\in[t_*,T)$, the intersections of $\gamma(\cdot,t)$ are pairwise transverse and $\mathcal I_\gamma(t)$ is finite and constant.
\end{lemma}

The next lemma follows from \cite[Theorem~5.1 and Section~6]{angenent1991parabolic};
see also Grayson's earlier localization theorem
\cite[Theorem~5.1]{Grayson1989}.

\begin{lemma}\label{lem:collars}
There is a finite set $Q\subset\R^2$ such that, whenever $\gamma(u,T)\notin Q$, the flow extends smoothly to time $T$ on a neighborhood of $u$, and $\gamma(\cdot,T)$ is an immersion on that neighborhood.
\end{lemma}

\begin{definition}\label{def:uniform-spatial-analyticity}
Consider an open interval $U\subset \R$, times $t_0<t_1$ and a smooth function $f:U\times[t_0,t_1]\rightarrow\R$. We say that the function $f$ is \emph{locally uniformly analytic in $x$ for $t\in[t_0,t_1]$} if for every compact interval $K\subset U$, there is a constant $M_0\ge1$ such that
\begin{equation}\label{eq:uniform-spatial-analyticity}
 \sup_{K\times[t_0,t_1]}|\partial_x^k f|
 \le M_0^{k+1}k!\qquad(k\ge0).
\end{equation}
The constant may depend on $K$ but not on $t$ or $k$.
\end{definition}

The following proposition follows from \cite{AnalyticSemiflows,Angenent1990};
see also \cite{Shao}.

\begin{proposition}\label{prop:graph-analyticity}
Let $l<r$ be two real numbers and let $y=y(x,t)$ be a smooth solution on $(l,r)\times[t_0,T]$ to the graph flow
\begin{equation}\label{eq:graph-csf}
 y_t=\frac{y_{xx}}{1+y_x^2}.
\end{equation}
For every $t_1\in(t_0,T)$, $y$ is locally uniformly analytic
in $x\in(l,r)$ for $t\in[t_1,T]$.
\end{proposition}

\section{Local backward uniqueness}
\label{sec:analytic-scalar}
The key in ruling out hairs is the following novel local backward uniqueness result.
\begin{theorem}\label{thm:analytic-scalar}
Let $U$ be a nonempty bounded open interval and $t_0<T<\infty$. Suppose the functions $h,a:U\times[t_0,T]\rightarrow\R$ are smooth with $a\ge a_*>0$ for some constant $a_*$ and they satisfy
\begin{equation}\label{eq:scalar-pde}
 h_t=(a h_x)_x.
\end{equation}
Assume that $h$ is locally uniformly analytic in $x\in U$ for $t\in[t_0,T]$. Suppose there is an integer $N\ge0$ such that, for every $t\in[t_0,T)$, the function $h(\cdot,t)$ has at most $N$ zeros, which are all simple. Then $h(\cdot,t)$ cannot converge to zero in $L^1(U)$ as $t\uparrow T$.
\end{theorem}

The proof controls a localized logarithmic integral. If $h$ vanishes at $T$,
this integral tends to infinity, whereas the following differential inequality
bounds its growth.

\begin{proposition}\label{prop:logarithmic-monotonicity}
Under the hypotheses of Theorem~\ref{thm:analytic-scalar}, there exist
constants $M,C>0$ and a real function $\chi\in C_c^\infty(U)$ with
$\int_U\chi^2\,dx=1$ such that
\begin{equation}\label{eq:logarithmic-smallness}
 \mathcal L(t)=\int_U\chi(x)^2\log\frac{M}{|h(x,t)|}\,dx
 \qquad(t_0\le t<T)
\end{equation}
is nonnegative, belongs to $C^1[t_0,T)$, and satisfies
\begin{equation}\label{eq:logarithmic-monotonicity}
 \mathcal L'(t)\le C\bigl(1+\mathcal L(t)\bigr)
 \qquad(t_0\le t<T).
\end{equation}
\end{proposition}

The logarithmic singularities at the simple zeros are integrable.
The proof of the proposition is given in Section~\ref{sec:spatial-log}.

\begin{proof}[Proof of Theorem~\ref{thm:analytic-scalar}]
Suppose $h(\cdot,t)\to0$ in $L^1(U)$ as $t\uparrow T$.
Continuity implies $h(\cdot,T)=0$ on $U$, hence $h(\cdot,t)\to0$
uniformly on $\operatorname{supp}\chi$. Since $\int_U\chi^2\,dx=1$,
we have $\mathcal L(t)\to\infty$. On the other hand,
Proposition~\ref{prop:logarithmic-monotonicity} and Gronwall's inequality give
\[
 1+\mathcal L(t)
 \le e^{C(t-t_0)}\bigl(1+\mathcal L(t_0)\bigr),
\]
a contradiction.
\end{proof}
Backward uniqueness for complete hypersurface mean curvature flows with uniformly bounded second fundamental forms was established by Huang~\cite{Huang2019}. In the local graphical setting, backward uniqueness can fail without additional assumptions; see the constructions of Huang--Zhao~\cite{HuangZhao2025}. 
\section{Proof of the main theorem}
\label{sec:application}

\begin{proof}[Proof of Theorem~\ref{thm:main}]
Choose $t_*$ according to Lemma~\ref{lem:crossings}.

We argue by contradiction. Suppose the limit curve $\gamma_T$ has a hair (Definition~\ref{def:hair}), and let $\Gamma=\gamma_T(J_1)=\gamma_T(J_2)$ be its common non-constant arc.

Choose $p$ in $\Gamma$, away from its two endpoints and the finite set $Q$ of Lemma~\ref{lem:collars}. The preimages of the point $p$ in $J_1,J_2$ are distinct interior points. Lemma~\ref{lem:collars} gives disjoint parameter neighborhoods, contained in the interiors of $J_1,J_2$, on which the flow extends smoothly to $T$ with immersed terminal slices. Their terminal images share an open subarc of $\Gamma$ containing $p$.

Choose coordinates so that the $x$-axis is not perpendicular to their common tangent at $p$. After shrinking the parameter neighborhoods and taking $t_0\in[t_*,T)$ sufficiently close to $T$, write the two branches as $(x,y_i(x,t))$, $i=1,2$, where $y_1,y_2$ are smooth on $[l,r]\times[t_0,T]$. Shrinking $[l,r]$ if necessary, we may assume
\[
 y_1(x,T)=y_2(x,T)\qquad\text{for all }x\in[l,r].
\]
We define the graph difference to be $h=y_1-y_2$. 

It follows from \cite[\S~5, pp.~590--591]{Ang91Nodal} that
\begin{equation}\label{eq:gap-divergence}
 h_t=(a h_x)_x,\qquad
 a=\int_0^1
 \frac{d\theta}{1+\bigl((1-\theta)(y_2)_x+\theta(y_1)_x\bigr)^2}.
\end{equation}
The coefficient $a$ is smooth and uniformly positive on $[l,r]\times[t_0,T]$.

By Lemma~\ref{lem:crossings}, on $[t_0,T)$, the number of zeros of $h$ is uniformly bounded from above
and all zeros of $h$ are simple.

Choose an open interval $U\Subset(l,r)$ and $t_1\in(t_0,T)$.
Proposition~\ref{prop:graph-analyticity}, applied to $y_1,y_2$, shows
that $h=y_1-y_2$ is locally uniformly analytic in $x\in U$ for
$t\in[t_1,T]$. Thus Theorem~\ref{thm:analytic-scalar} applies on
$U\times[t_1,T]$.
Since $h(\cdot,t)\to0$ uniformly on $U$, it also converges to zero
in $L^1(U)$, a contradiction.
\end{proof}

\section{Logarithmic differential inequality}
\label{sec:spatial-log}
The goal of this section is to prove Proposition~\ref{prop:logarithmic-monotonicity}. Write $D_r=\{z\in\mathbb C:|z|<r\}$. We first consider the special case $U=(-4,4)$, assuming also that $h(\cdot,t)$ extends holomorphically to $D_4$ with
\[
 \sup_{t\in[t_0,T]}\|h(\cdot,t)\|_{L^\infty(D_4)}\le M.
\]
The general case follows by localization and a change of spatial variables at the end of the section.

We use $\operatorname{p.v.}$ to denote the Cauchy principal value, taken symmetrically at each real zero of the denominator.

For a real function $\chi\in C_c^\infty(-1,1)$ with $\int_{-1}^1\chi^2=1$ to be chosen, formally
\begin{equation}
\label{time differentiation}
 \mathcal L'(t)= -\operatorname{p.v.}\!\int_{-1}^1
 \chi^2\frac{(ah_x)_x}{h}\,dx,
\end{equation}
which we aim to bound from above by $ C\bigl(1+\mathcal L(t)\bigr)$.

Fix $t\in[t_0,T)$, and let $r_1,\ldots,r_m$ be all the real zeros of
$h(\cdot,t)$ in $(-2,2)$. Set
\begin{equation}
\label{eq:p, the collection of real zeros}    
p(x)=\prod_{i=1}^m(x-r_i),
\end{equation}
with $p\equiv1$ if $m=0$. Since these zeros are simple, the quotient
$h(\cdot,t)/p$ extends smoothly across each $r_i$, with nonzero value
$h_x(r_i,t)/p'(r_i)$. It is therefore nowhere zero on $(-2,2)$ and has
constant sign. Thus
\[
g=|h(\cdot,t)/p|
\]
is smooth and strictly positive, and $h(\cdot,t)=\pm pg$ on $(-2,2)$. With primes denoting spatial
derivatives, the identity
\begin{equation}\label{eq:three-logarithmic-terms}
 \frac{(ah')'}h
 =\frac{(ag')'}g+\frac{(ap')'}p
       +2a\frac{p'}p\frac{g'}g
\end{equation}
reduces the problem to estimate these three terms: the positive-factor term $\frac{(ag')'}g$, the
real-zero term $\frac{(ap')'}p$, and the mixed term $2a\frac{p'}p\frac{g'}g$. We prove these estimates
separately in Lemma~\ref{lem:positive-factor}, Lemma~\ref{lem:real-zero} and Lemma~\ref{lem:mixed-term}, then combine them and justify the time differentiation \eqref{time differentiation}.

 We extend compactly supported functions by zero when integrating over $\R$.

\begin{lemma}[Positive-factor estimate]\label{lem:positive-factor}
We have
\begin{equation}\label{eq:positive-factor}
 \int_{-1}^1\chi^2\frac{(ag')'}g\,dx
 \ge-\int_{-1}^1 a(\chi')^2\,dx.
\end{equation}
In particular, this bound is independent of $g$.
\end{lemma}

\begin{proof}
Since $\chi$ vanishes near $\pm1$, integration by parts gives no boundary
term, we obtain
\[
\begin{aligned}
 \int_{-1}^1\chi^2\frac{(ag')'}g\,dx
 &=-\int_{-1}^1 ag'\left(\frac{\chi^2}{g}\right)'dx=\int_{-1}^1a\left[\chi^2\left(\frac{g'}g\right)^2
             -2\chi\chi'\frac{g'}g\right]dx\\
 &=\int_{-1}^1a\left[
     \left(\chi\frac{g'}g-\chi'\right)^2-(\chi')^2\right]dx
     \ge-\int_{-1}^1 a(\chi')^2\,dx.
\end{aligned}
\]
where we expand the derivative and complete the square.
\end{proof}

\begin{definition}
For $w\in C^1(\R)\cap L^2(\R)$, we define its \emph{Hilbert transform} by
\[
 \mathscr{H}w(r):=\operatorname{p.v.}\int_\R\frac{w(x)}{x-r}\,dx,
 \qquad r\in\R.
\]
\end{definition}
In the following lemma, we collect the classical facts of the Hilbert transform; see King~\cite[\S\S3.1, 3.4, 4.8, and 7.5]{King2009}.
\begin{lemma}\label{lem:principal-value}
\begin{enumerate}
\renewcommand{\labelenumi}{\textup{(\alph{enumi})}}
\renewcommand{\theenumi}{\alph{enumi}}
\item\label{lem:hilbert-regularity}
For $w\in C_c^2(\R)$, one has $\mathscr{H}w\in C^1(\R)$,
$(\mathscr{H}w)'=\mathscr{H}(w')$, and
\begin{align}
 \|\mathscr{H}w\|_\infty&\le2\|w'\|_\infty+\|w\|_{L^1(\R)},
 \label{eq:single-real-pole}\\
 \|(\mathscr{H}w)'\|_\infty&\le2\|w''\|_\infty+\|w'\|_{L^1(\R)}.
 \label{eq:real-pole-derivative}
\end{align}
\item\label{lem:hilbert-log-potential}
For $w\in C_c^2(\R)$,
\begin{equation}\label{eq:hilbert-log-potential}
 \frac{d}{dr}\int_\R w(x)\log|x-r|\,dx=-\mathscr{H}w(r),
 \qquad r\in\R.
\end{equation}
\item\label{lem:hilbert-rational-kernel}
For $\alpha\in\R$ and $\beta>0$, set \(
 K_{\alpha,\beta}(x)=\frac{x-\alpha}{(x-\alpha)^2+\beta^2},
\)
then
\begin{equation}\label{eq:hilbert-rational-kernel}
 \mathscr{H}K_{\alpha,\beta}(r)
 =\frac{\pi\beta}{(r-\alpha)^2+\beta^2}\ge0,
 \qquad r\in\R.
\end{equation}
\end{enumerate}
\end{lemma}

\begin{lemma}[Real-zero estimate]\label{lem:real-zero}
We have a constant $C_\chi$ depending only on $\chi$ such that
\begin{equation}\label{eq:real-zero}
 \left|\operatorname{p.v.}\!\int_{-1}^1
       \chi^2\frac{(ap')'}p\,dx\right|
 \le C_\chi\|a\|_{C^2[-1,1]}(m^2+m),
\end{equation}
where $m$ is the number of the real zeros of $h(\cdot,t)$ in $(-2,2)$. 
\end{lemma}

\begin{proof}
By \eqref{eq:p, the collection of real zeros} and direct computations, one has
\[
 \frac{(ap')'}p
 =a'\sum_i\frac1{x-r_i}
   +a\sum_{i\ne j}\frac1{(x-r_i)(x-r_j)}.
\]
Put $w=a\chi^2$ and $v=a'\chi^2\in C_c^2(\R)$, extended by zero outside of support of $\chi$.

By \eqref{eq:single-real-pole},
\(
 |\mathscr{H}v(r_i)|=\left|\operatorname{p.v.}\!\int_\R\frac{v(x)}{x-r_i}\,dx\right|
 \le 2\|v'\|_\infty+\|v\|_{L^1(\R)}
 \le C_\chi\|a\|_{C^2[-1,1]}.
\)

For $i\ne j$, partial fractions give
\[
\begin{aligned}
 \operatorname{p.v.}\!\int_\R
 \frac{w(x)}{(x-r_i)(x-r_j)}\,dx
 =\frac1{r_i-r_j}\left(
   \operatorname{p.v.}\!\int_\R\frac{w(x)}{x-r_i}
   -\frac{w(x)}{x-r_j}\,dx\right)
   =\frac{\mathscr{H}w(r_i)-\mathscr{H}w(r_j)}{r_i-r_j},
\end{aligned}
\]
whose absolute value is at most $\|(\mathscr{H}w)'\|_\infty$.
Equations~\eqref{eq:single-real-pole}--\eqref{eq:real-pole-derivative}
bound these terms uniformly, including as the roots approach one another.
Summing the $m$ single terms and $m(m-1)$ pair terms proves the estimate.
\end{proof}

\begin{definition}
For $\beta>0$ and $F\in L^2(\R)$, define the \emph{$\beta$-regularized Hilbert transform} by
\[
 \mathscr{H}_\beta F(\alpha)
 :=\int_\R F(x)\frac{x-\alpha}{(x-\alpha)^2+\beta^2}\,dx,
 \qquad \alpha\in\R.
\]
\end{definition}

\begin{lemma}[Uniform bound]\label{lem:poisson-representation}
If $\beta>0$, $F\in C^1(\R)\cap L^2(\R)$ and $\mathscr{H}F\in L^\infty(\R)$, then
\[
 \|\mathscr{H}_\beta F\|_\infty
 \le \|\mathscr{H}F\|_\infty.
\]
\end{lemma}

\begin{proof}
By the Poisson representation
\cite[\S5.1.3, (5.1.31), pp.~323--324]{Grafakos2014},
$\mathscr{H}_\beta F$ is the convolution of $\mathscr{H}F$
with a nonnegative kernel of integral one, which gives the bound.
\end{proof}
\begin{lemma}[One real zero and one conjugate pair]\label{lem:real-complex-pair}
For a nonnegative $w\in C_c^2(-1,1)$, $r,\alpha\in\R$, and $\beta>0$,
we have
\begin{equation}\label{eq:real-complex-pair}
 \operatorname{p.v.}\!\int_\R\frac{w(x)}{x-r}
       \frac{2(x-\alpha)}{(x-\alpha)^2+\beta^2}\,dx
 \ge-10\|w\|_{C^2(\R)}.
\end{equation}
\end{lemma}

\begin{proof}
Write
\[
 F_r(x)=\frac{w(x)-w(r)}{x-r}
       =\int_0^1 w'(r+\theta(x-r))\,d\theta,
 \qquad F_r(r)=w'(r).
\]
The left side of \eqref{eq:real-complex-pair} is $2w(r)J+2R$, where
\[
 \begin{split}
 J=\operatorname{p.v.}\!\int_\R
 \frac{x-\alpha}{(x-r)((x-\alpha)^2+\beta^2)}\,dx,\quad
 R=\int_\R F_r(x)\frac{x-\alpha}{(x-\alpha)^2+\beta^2}\,dx.
 \end{split}
\]
By Lemma~\ref{lem:principal-value}\textup{(\ref{lem:hilbert-rational-kernel})},
\(
 J=\mathscr{H}K_{\alpha,\beta}(r)
 =\frac{\pi\beta}{(r-\alpha)^2+\beta^2}\ge0.
\)

The integral representation and the decay $F_r(x)=O(|x|^{-1})$ as
$|x|\to\infty$ give $F_r\in C^1(\R)\cap L^2(\R)$.
For $y\ne r$, partial fractions give
\[
 \frac{F_r(x)}{x-y}
 =\frac1{y-r}\left(
 \frac{w(x)}{x-y}-\frac{w(x)}{x-r}\right)
 -\frac{w(r)}{(x-r)(x-y)}.
\]
Taking principal values in the integration variable $x$ at $x=r$ and $x=y$, we also have
\[
 \operatorname{p.v.}\!\int_\R\frac{dx}{(x-r)(x-y)}
 =\frac1{y-r}\lim_{A\to\infty}
 \left[\log\left|\frac{x-y}{x-r}\right|\right]_{-A}^{A}
 =0.
\]
Since $F_r$ is continuous at $r$, integrating the partial-fraction identity gives
\[
 \mathscr{H}F_r(y)
 =\frac{\mathscr{H}w(y)-\mathscr{H}w(r)}{y-r},\qquad y\ne r,
\]
with value $(\mathscr{H}w)'(r)$ at $y=r$.
Lemma~\ref{lem:poisson-representation} and
\eqref{eq:real-pole-derivative} therefore give
\[
\begin{aligned}
 |R|=|\mathscr{H}_\beta F_r(\alpha)|
 \le\|\mathscr{H}F_r\|_\infty
 \le\|(\mathscr{H}w)'\|_\infty\le2\|w''\|_\infty+\|w'\|_{L^1(\R)}
 \le4\|w\|_{C^2(\R)}.
\end{aligned}
\]
Since $w(r)J\ge0$, one has
\(
 2w(r)J+2R\ge-2|R|
 \ge-10\|w\|_{C^2(\R)},
\)
which proves \eqref{eq:real-complex-pair}.
\end{proof}

The following is the Poisson--Jensen formula; see
Ahlfors~\cite[Ch.~5, \S3.1, (45), p.~208]{Ahlfors1979}.
\begin{lemma}[Poisson--Jensen formula]\label{lem:poisson-jensen}
Let $R>0$ and let $f$ be holomorphic on a neighborhood of
$\overline{D_R}$, with no zeros on $\partial D_R$.
Let $\zeta_1,\ldots,\zeta_n$ list its zeros in $D_R$,
counted with multiplicity. For $z\in D_R$ with $f(z)\ne0$,
\[
\begin{aligned}
 \log|f(z)|
 =\frac1{2\pi}\int_0^{2\pi}
 \frac{R^2-|z|^2}{|Re^{i\theta}-z|^2}
 \log|f(Re^{i\theta})|\,d\theta
 -\sum_{j=1}^n
 \log\left|\frac{R^2-\overline{\zeta_j}z}{R(z-\zeta_j)}\right|.
\end{aligned}
\]
\end{lemma}

\begin{lemma}[Harnack's inequality on a disk]\label{lem:harmonic-average}
Let $R>0$ and let $u$ be a nonnegative harmonic function on $D_R$. Then
\[
 \frac{R-|z|}{R+|z|}u(0)\le u(z)
 \le\frac{R+|z|}{R-|z|}u(0),\qquad z\in D_R.
\]
\end{lemma}

\begin{lemma}[Decomposition of $g'/g$]\label{lem:positive-factor-poles}
Let $z_1=\alpha_1+i\beta_1,\ldots,z_k=\alpha_k+i\beta_k$
list all zeros of $h$ in $D_2$ with positive imaginary part $(\beta_j>0)$, and a zero of order $\ell$
appears $\ell$ times in the list. There is a real smooth function $q$ on
$[-1,1]$ such that
\begin{equation}\label{eq:positive-factor-poles}
 \frac{g'}g=q+2\sum_{j=1}^k
 \frac{x-\alpha_j}{(x-\alpha_j)^2+\beta_j^2},
 \qquad x\in[-1,1],
\end{equation}
and
\begin{equation}\label{eq:smooth-remainder-bound}
 \|q\|_{C^1[-1,1]}+k\le C\mathcal L(t),
\end{equation}
where $C$ is a universal constant.
\end{lemma}

\begin{proof}
Since $h$ is real on $(-4,4)$, one has
$h(\overline z)=\overline{h(z)}$ on $D_4$.
Thus its nonreal zeros occur in conjugate pairs with equal multiplicities.
Let $\zeta_1,\ldots,\zeta_n$ list all zeros of $h$ in $D_2$,
counted with multiplicity, so that $n=m+2k$, and set
\[
 A(z)=\frac{h(z)}{\prod_{\nu=1}^n(z-\zeta_\nu)}
 =\frac{h(z)}{p(z)\prod_{j=1}^k(z-z_j)(z-\overline{z_j})}.
\]
After removing the singularities at these zeros, $A$ is holomorphic on
$D_4$, has no zeros in $D_2$, and is real on $(-2,2)$.
For real $x\in(-2,2)$,
\(
 g(x)=|A(x)|\prod_{j=1}^k\bigl((x-\alpha_j)^2+\beta_j^2\bigr).
\)
Therefore the real smooth function
\begin{equation}\label{eq:q-definition}
 q=\frac{A'}A
\end{equation}
satisfies \eqref{eq:positive-factor-poles} by logarithmic differentiation.

On $\partial D_3$, each factor $z-\zeta_\nu$ has modulus at least one,
so $|A|\le |h|\le M$ there. The maximum modulus principle gives $|A| \le M$
on $D_3$. Consequently, the function 
\[
u=\log(M/|A|)
\] 
is nonnegative and harmonic on $D_2$.

Choose $R\in(3,4)$ such that $h$ has no zeros on $\partial D_R$.
For $|x|\le1$ and $|\zeta|\le2$, by direct computations
\[
 1-\left|\frac{R(x-\zeta)}{R^2-\overline\zeta x}\right|^2
 =\frac{(R^2-x^2)(R^2-|\zeta|^2)}{|R^2-\overline\zeta x|^2}
 \ge\frac{(R^2-1)(R^2-4)}{(R^2+2)^2},
\]
and hence
\[
 \left|\frac{R(x-\zeta)}{R^2-\overline\zeta x}\right|
 \le\frac{3R}{R^2+2}\le\frac9{11}.
\]
Since $|h|\le M$ on $\partial D_R$ and the Poisson kernel is
nonnegative with normalized integral one,
\[
 \frac1{2\pi}\int_0^{2\pi}
 \frac{R^2-x^2}{|Re^{i\theta}-x|^2}
 \log|h(Re^{i\theta})|\,d\theta
 \le\log M,\qquad |x|\le1.
\]
Applying Lemma~\ref{lem:poisson-jensen} to $h$ and discarding the
nonnegative contributions from zeros outside $D_2$ gives
\[
 \log\frac{M}{|h(x)|}
 \ge\sum_{\nu=1}^n
 \log\left|\frac{R^2-\overline{\zeta_\nu}x}{R(x-\zeta_\nu)}\right|
 \ge n\log\frac{11}{9},
\]
for $x\in[-1,1]$ away from the real zeros.
The logarithmic singularities are integrable, so integration against
$\chi^2$ yields
\begin{equation}\label{eq:zero-count}
 n\log\frac{11}{9}\le\mathcal L(t).
\end{equation}
Moreover, $|x-\zeta_\nu|\le3$ on $[-1,1]$, and therefore
\[
\begin{aligned}
 \int_{-1}^1\chi^2u\,dx
 =\mathcal L(t)+\sum_{\nu=1}^n
   \int_{-1}^1\chi^2\log|x-\zeta_\nu|\,dx
   \le\mathcal L(t)+n\log3\le C\mathcal L(t).
\end{aligned}
\]
Lemma~\ref{lem:harmonic-average} with $R=2$ gives
$u(x)\ge u(0)/3$ on $[-1,1]$ and $u(z)\le7u(0)$ on $D_{3/2}$.
Since $\int_{-1}^1\chi^2=1$, it follows that
\[
 \sup_{D_{3/2}}u\le7u(0)
 \le21\int_{-1}^1\chi^2u\,dx\le C\mathcal L(t).
\]
Interior derivative estimates for harmonic functions, together with
$q=-u_x$ on the real interval, now give
\[
 \|q\|_{C^1[-1,1]}\le C\mathcal L(t).
\]
Combining this with $k\le n/2$ and \eqref{eq:zero-count}
proves \eqref{eq:smooth-remainder-bound}.
\end{proof}

\begin{lemma}[Mixed-term estimate]\label{lem:mixed-term}
We have
\begin{equation}\label{eq:mixed-term}
 \operatorname{p.v.}\!\int_{-1}^1
 2a\chi^2\frac{p'}p\frac{g'}g\,dx\ge-C\mathcal L(t),
\end{equation}
where $C$ depends only on $N$, $\chi$, and $\|a\|_{C^2[-1,1]}$.
\end{lemma}

\begin{proof}
Put $w=a\chi^2\ge0$ and use $q,\alpha_j,\beta_j$ from
Lemma~\ref{lem:positive-factor-poles}. Since $p'/p=\sum_i(x-r_i)^{-1}$,
\eqref{eq:single-real-pole}, applied to $wq$ extended by zero,
gives
\[
 \begin{aligned}
 \left|\operatorname{p.v.}\!\int_{-1}^1
 2wq\frac{p'}p\,dx\right|
 \le2\sum_{i=1}^m\left|\mathscr{H}(wq)(r_i)\right|
 \le2m\bigl(2\|(wq)'\|_\infty+\|wq\|_{L^1(\R)}\bigr)
 \le Cm\|q\|_{C^1[-1,1]},
 \end{aligned}
\]
where the last inequality uses $(wq)'=w'q+wq'$ and
$\|wq\|_{L^1(\R)}\le2\|w\|_\infty\|q\|_{L^\infty[-1,1]}$. By Lemma~\ref{lem:real-complex-pair},
\[
 4\sum_{i=1}^m\sum_{j=1}^k
 \operatorname{p.v.}\!\int_\R\frac{w(x)}{x-r_i}
 \frac{x-\alpha_j}{(x-\alpha_j)^2+\beta_j^2}\,dx
 \ge-20mk\|w\|_{C^2(\R)}\ge-Cmk.
\]
Thus by \eqref{eq:positive-factor-poles},
\[
 \operatorname{p.v.}\!\int_{-1}^1
 2a\chi^2\frac{p'}p\frac{g'}g\,dx
 \ge-Cm\bigl(\|q\|_{C^1[-1,1]}+k\bigr)\ge-C\mathcal L(t),
\]
using $m\le N$ and \eqref{eq:smooth-remainder-bound}.
\end{proof}

\paragraph{Combining the estimates.}
Apply
Lemmas~\ref{lem:positive-factor}, \ref{lem:real-zero}, and
\ref{lem:mixed-term} to the three terms in
\eqref{eq:three-logarithmic-terms}. Since $m\le N$, this gives
\begin{equation}\label{eq:logarithmic-derivative}
 \operatorname{p.v.}\!\int_{-1}^1\chi^2\frac{(ah')'}h\,dx
 \ge-C(1+\mathcal L(t)),
\end{equation}
where $C$ depends only on $N$, $\chi$, and $\|a\|_{C^2[-1,1]}$.

\begin{proof}[Proof of Proposition~\ref{prop:logarithmic-monotonicity}]
\emph{The normalized case.}
First assume $U=(-4,4)$ and the uniform holomorphic bound $M$ as at the start of \S~\ref{sec:spatial-log}.
Fix a real $\chi\in C_c^\infty(-1,1)$ with $\int_{-1}^1\chi^2=1$.
For $t<T$, $h$ has at most $N$ zeros, so $\mathcal L(t)$ is finite and nonnegative.

Fix $t_1\in[t_0,T)$. Choose $J=(x_-,x_+)$ with
$[-1,1]\subset J\Subset(-2,2)$ and $h(x_-,t_1)h(x_+,t_1)\ne0$;
this is possible because there are only finitely many zeros at $t_1$.
List the real zeros of $h$ in $J$ as $r_1(t_1),\ldots,r_\ell(t_1)$.
Choose open intervals $J_i$ around these zeros, with pairwise disjoint
closures contained in $J$, such that $h_x(\cdot,t_1)\ne0$ on each
$\overline{J_i}$. 

For sufficiently small $\delta>0$, set $I_1=(t_1-\delta,t_1+\delta)\cap[t_0,T)$.
The implicit function theorem gives smooth functions $r_i:I_1\to J_i$
with $h(r_i(t),t)=0$. After shrinking $\delta$, $h_x$ remains nonzero
on each $\overline{J_i}\times I_1$, so $r_i(t)$ is the only zero in $J_i$.
On the compact set $\overline J\setminus\bigcup_iJ_i$,
$|h(\cdot,t_1)|$ has a positive minimum. Shrinking $\delta$ once more,
continuity excludes zeros there for all $t\in I_1$.
Thus the zeros of $h(\cdot,t)$ in $J$ are exactly
$r_1(t),\ldots,r_\ell(t)$ throughout $I_1$.

Dividing out these simple zeros gives
\[
 h(x,t)=v(x,t)\prod_{i=1}^{\ell}(x-r_i(t)),\qquad (x,t)\in J\times I_1,
\]
where $v$ is smooth and nonvanishing. Since $\int\chi^2=1$, this factorization gives, for $t\in I_1$,
\[
 \mathcal L(t)=\log M-\int_{-1}^1\chi^2\log|v(x,t)|\,dx
 -\sum_{i=1}^{\ell}\int_{-1}^1\chi(x)^2\log|x-r_i(t)|\,dx.
\]
By Lemma~\ref{lem:principal-value}\textup{(\ref{lem:hilbert-log-potential})},
applied to $w=\chi^2$ extended by zero, differentiating the expression
for $\mathcal L$ and the factorization of $h$ gives
\[
 \begin{aligned}
 \mathcal L'(t)
 &=-\int_{-1}^1\chi^2\frac{v_t}{v}\,dx
   +\sum_{i=1}^{\ell}r_i'(t)\mathscr{H}(\chi^2)(r_i(t))\\
 &=-\operatorname{p.v.}\!\int_{-1}^1\chi^2\frac{h_t}{h}\,dx
 =-\operatorname{p.v.}\!\int_{-1}^1\chi^2\frac{(ah_x)_x}{h}\,dx.
 \end{aligned}
\]
The fixed smooth cutoff makes this valid also when a zero crosses the
boundary of its support. Since $t_1$ was arbitrary, by Lemma~\ref{lem:principal-value}\textup{(\ref{lem:hilbert-regularity})} and the smoothness of $r_i$, one has $\mathcal L\in C^1[t_0,T)$.

Apply \eqref{eq:logarithmic-derivative} to $h(\cdot,t)$ at each fixed
time. The real zeros are simple and number at most $N$, and smoothness
of $a$ on $[-1,1]\times[t_0,T]$ gives a uniform $C^2$ bound in space.
We obtain
\[
 \mathcal L'(t)\le C\bigl(1+\mathcal L(t)\bigr).
\]

\smallskip\noindent\emph{Localization and change of variables.}
For a general interval $U$, the factorial derivative bounds in
Definition~\ref{def:uniform-spatial-analyticity} and Taylor's formula
give $x_0\in U$, $\rho>0$ and $M>0$ such that
$[x_0-4\rho,x_0+4\rho]\Subset U$ and
$h(x_0+\rho x,t)$ extends holomorphically to $D_4$, bounded there
by $M$ uniformly for $t\in[t_0,T]$.
Set
\[
 \widetilde h(x,t)=h(x_0+\rho x,t),\qquad
 \widetilde a(x,t)=\rho^{-2}a(x_0+\rho x,t).
\]
Then $\widetilde h_t=(\widetilde a\,\widetilde h_x)_x$, and these
functions satisfy the hypotheses of the normalized case on $(-4,4)$ as at the start of \S~\ref{sec:spatial-log}.
Choose a real $\chi\in C_c^\infty(x_0-\rho,x_0+\rho)$ with
$\int_U\chi^2=1$, and put
$\widetilde\chi(x)=\sqrt\rho\,\chi(x_0+\rho x)$.
This cutoff has squared integral one, and changing variables gives
\[
 \int_{-1}^1\widetilde\chi^2
       \log\frac{M}{|\widetilde h(x,t)|}\,dx
 =\int_U\chi^2\log\frac{M}{|h(x,t)|}\,dx
 =\mathcal L(t).
\]
The normalized case therefore gives all the conclusions of the proposition.
\end{proof}

\end{document}